\documentclass[11pt,letterpaper]{article}
\usepackage[letterpaper,margin=1in]{geometry}
\usepackage[T1]{fontenc}
\usepackage{lmodern,microtype,amsmath,amssymb,amsthm,graphicx}
\newcommand{\paperauthor}{Brendan O’Donoghue}
\usepackage[hidelinks,pdfauthor={\paperauthor},pdftitle={Heavy-ball Frank–Wolfe can converge or cycle on the same problem depending on the split}]{hyperref}
\newtheorem{theorem}{Theorem}
\DeclareMathOperator{\Lip}{Lip}
\DeclareMathOperator{\sgn}{sgn}
\begin{document}
\enlargethispage{1.5\baselineskip}
\begin{center}
  {\LARGE\bfseries Heavy-ball Frank--Wolfe can converge or cycle\\ on the same problem depending on the split\par}
  \smallskip
  {\large\paperauthor\par}
  {\small Google DeepMind\quad\href{mailto:bodonoghue85@gmail.com}{\nolinkurl{bodonoghue85@gmail.com}}\par}
\end{center}

\begin{abstract}
We split a one-dimensional quadratic in two ways and run heavy-ball
Frank--Wolfe from the same initial point, with the same initial momentum
and the same constant step. With quadratic summands the iterates converge
to the minimizer. With smooth, strongly convex summands they approach an
attracting four-cycle. The two decompositions even have identical
Lipschitz constants for the maps evaluated by the algorithm. We give the
four states explicitly and prove a small-step convergence bound whose
order is sharp over the full class of composite problems and initial states.
\end{abstract}

\section{Two ways to split a quadratic}
Consider the composite minimization problem
\begin{equation}\label{eq:problem}
  \min_{x\in\mathbb R^n} F(x), \qquad F(x)=g(x)+h(x).
\end{equation}
Suppose $g$ is closed, proper and strongly convex, and $h$ is convex with
Lipschitz gradient. Given a weight $0<\eta<1$, the iteration we study is
\begin{equation}\label{eq:method}
\begin{aligned}
  q_{k+1}&=(1-\eta)q_k-\eta\nabla h(x_k),\\
  x_{k+1}&=(1-\eta)x_k+\eta\nabla g^*(q_{k+1}).
\end{aligned}
\end{equation}
Thus $q$ averages negative gradients and $x$ averages the responses
$\nabla g^*(q)=\arg\min_z\{g(z)-\langle q,z\rangle\}$. These are the
equal-weight heavy-ball Frank--Wolfe updates~\cite[Alg.~2]{li} applied
to $\min\{h(x)+s:s\ge g(x)\}$. The usual initialization is
$q_0=-\nabla h(x_0)$. How much can changing the decomposition affect
convergence if we fix both $F$ and the Lipschitz constants of the two maps?

\begin{theorem}\label{thm:cycle}
Let $F(x)=291x^2/2$ on $\mathbb R$ and take $\eta=1/11$.
There are two decompositions $F=g+h$ into $C^\infty$, strongly convex
summands, both with $\Lip((g^*)')=1$ and $\Lip(h')=290$.
For the first, $x_k\to0$ from every initial state. For the second, the
iteration has an exponentially attracting orbit of least period four.
Starting at $x_0=-4/289$ gives $q_0=4$ for both decompositions and
leads to the cycle for the second.
\end{theorem}

\setlength{\intextsep}{5pt}
\begin{figure}[!ht]
\centering
\includegraphics[width=.76\linewidth]{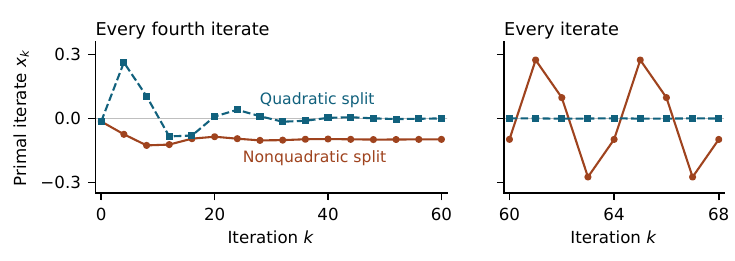}
\caption{Primal iterates from the shared initialization in Theorem~\ref{thm:cycle}.
Sampling every fourth step shows convergence to one phase of the cycle.
The last two periods show all four primal values.}
\label{fig:comparison}
\end{figure}

\section{Construction and proof}
For the quadratic split take $g_0(x)=x^2/2-(4/289)x$ and $h_0=F-g_0$.
The linear term matches the initial gradient to that of the second split.
Set $h_1=F-g_1$ and construct $g_1$ through its response
$R=(g_1^*)'$. Start with the odd piecewise linear function
\[
 r(q)=\begin{cases}
 q/2 & |q|\le 2,\\
 q-\sgn(q) & |q|>2.
 \end{cases}
\]
Let $R$ be the convolution of $r$ with any even $C^\infty$ probability
density supported on $[-\delta,\delta]$, where $\delta=1/64$.
The slopes of $r$ are between $1/2$
and $1$, so $1/2\le R'\le 1$. Convolution preserves an affine function
wherever the averaging interval lies in one piece. Thus
\begin{equation}\label{eq:branches}
 R(q)=q/2 \quad (|q|<2-\delta),\qquad
 R(q)=q-\sgn(q) \quad (|q|>2+\delta).
\end{equation}
Define $g_1$ as the conjugate of $q\mapsto\int_0^q R(s)\,ds$.
Then $g_1'=R^{-1}$, so $1\le g_1''\le 2$ and $289\le h_1''\le 290$.
In particular $h_1$ has condition number $290/289$. For sufficiently large
arguments, $R'=1$ and $h_1''=290$, so both Lipschitz constants are
attained. The quadratic split has these same slopes everywhere.

\paragraph{The four states.}
For $|x|<1-\delta/2$, the central piece of~\eqref{eq:branches} gives
$g_1'(x)=2x$, hence $h_1'(x)=289x$. On any step with $|x|<1-\delta/2$
and $|q^+|>2+\delta$, the nonlinear split has the update
\[
  q^+=(10q-289x)/11,\qquad
  x^+=(10x+q^+-\sgn(q^+))/11 .
\]
In $(x,q)$ coordinates, set
\[
  z_0=(14/51,5),\qquad z_1=(5/51,-8/3).
\]
Direct substitution gives $z_0\mapsto z_1\mapsto -z_0$.
Oddness gives the remaining two steps, $-z_0\mapsto-z_1\mapsto z_0$.
All four states are distinct, and the branch inequalities are strict.
In particular the primal coordinate itself cycles, as Figure~\ref{fig:comparison} illustrates.

\paragraph{Why the cycle attracts.}
On the two tails the update has the same linear part, but the translation
in $x^+$ switches between $+1/11$ and $-1/11$. Along the cycle each
translation acts twice in succession. They sustain the four nonzero
states while perturbations from those states decay.

To see the decay, write $\beta=10/11$. If $c=h''(x)$ and
$s=(g^*)''(q^+)$, the Jacobian in~\eqref{eq:method} has determinant
$\beta^2$ and trace $2\beta-\eta^2cs$. For the nonlinear split,
$289/2\le cs\le290$, so $0<\eta^2cs<4\beta$. Every one-step
Jacobian therefore has conjugate eigenvalues of modulus $\beta$.
All four cycle points have the \emph{same} Jacobian ($c=289$, $s=1$),
so the four-step return map has spectral radius $\beta^4<1$.
The origin also attracts nearby states. There the map is linear with
$c=289$, $s=1/2$. For the quadratic split the map is affine everywhere,
with $c=290$, $s=1$. Every start converges to its fixed point $(0,-4/289)$.

\paragraph{Which attractor does the shared starting point reach?}
Both splits give $q_0=-h'(x_0)=4$ at $x_0=-4/289$.
For the nonlinear split, measure displacement $(u,p)$ from a cycle point by
\[
 E(u,p)=289u^2-(289/11)up+(10/11)p^2.
\]
The first ten steps give $E(x_{10}-5/51,q_{10}+8/3)<1/9$ relative to
$z_1$ (Table~\ref{tab:start}). Completing the square shows that
$E<1/9$ implies $|u|<1/25$ and $|p|<3/5$. The first bound keeps $x$
in the central region where $h_1'(x)=289x$, so the affine update predicts
the true next momentum. Under this affine update, direct substitution
gives $E^+=\beta^2 E$. Hence $|p^+|<3/5$, which puts the true $q^+$ on
the predicted tail because $8/3-3/5>2+\delta$. The primal update
therefore agrees as well. Induction gives geometric convergence to the cycle.

\section{Which steps are safe?}
Classical heavy-ball cycles are known even in one dimension~\cite{lrp,gtd,fot}.
Theorem~\ref{thm:cycle} keeps the entire objective and both oracle constants
fixed while changing the decomposition. The constants still give a
sufficient step that works for \emph{every} decomposition in their class.

\begin{theorem}\label{thm:uniform}
For the class in~\eqref{eq:problem} satisfying
$\Lip(\nabla g^*)\Lip(\nabla h)\le M$, with $M>0$, every step
$0<\eta<1/(1+M)$ in~\eqref{eq:method} gives geometric convergence to
equilibrium from every initial state. As $M\to\infty$, the largest interval
of weights starting at zero with this uniform guarantee has length
$\Theta(1/M)$.
\end{theorem}

For the examples in Theorem~\ref{thm:cycle}, every start converges
when $\eta<1/291$. The cycle occurs at the larger weight $1/11$.
The sharpness example in Appendix~\ref{sec:uniform-proof} uses a
nonquadratic total objective and an unrestricted initial state. Whether
the same order is sharp for quadratic totals, or for starts with
$q_0=-\nabla h(x_0)$, is left open by the proof.

\paragraph{Connection to the flow.}
The continuous-time limit is the composite Hamiltonian descent
flow~\cite[Eq.~(14)]{om}, $\dot q=-\nabla h(x)-q$,
$\dot x=\nabla g^*(q)-x$. For every split, the energy $H=P+D$ defined in
Appendix~\ref{sec:uniform-proof} satisfies
\[
 \dot H=-\langle\nabla P(p),p\rangle-\langle\nabla D(u),u\rangle\le-H
\]
by convexity, where $p$ and $u$ are displacements from equilibrium.
Smoothness then gives $\|\nabla P(p)\|+\|\nabla D(u)\|=O(e^{-t/2})$.
Each state displacement obeys a linear damping equation driven by one
of these gradients, so the flow converges to equilibrium for every split.

Integrating the momentum and then the primal coordinate, each with the
other held fixed for time $-\log(1-\eta)$, gives~\eqref{eq:method}.
A primal half-step conjugates the symmetric Strang splitting to this
update by combining adjacent primal half-steps. Chen et al.~\cite[Eq.~(2), Sec.~3.1]{lion} identify the same flow within
Lion-$\mathcal K$. Their discrete Theorem~4.1 assumes distinct momentum
coefficients, while here both equal $1-\eta$.

\paragraph{Acknowledgment.}
The author used a generative AI assistant to help develop and check the
proofs, write the verification code, and edit the manuscript.

\pdfbookmark[1]{References}{refs}

\clearpage
\appendix
\refstepcounter{section}\label{sec:uniform-proof}
\section*{Appendix \thesection\quad Proof details}
\addcontentsline{toc}{section}{Appendix \thesection. Proof details}
\begin{table}[!ht]
\centering
\small\setlength{\tabcolsep}{3pt}
\begin{tabular}{@{}lrrrrrrrrrrr@{}}
\hline
$k$ & 0 & 1 & 2 & 3 & 4 & 5 & 6 & 7 & 8 & 9 & 10\\
$x_k$ & $-.014$ & $.260$ & $.037$ & $-.228$ & $-.074$ & $.222$ & $.108$ & $-.237$ & $-.126$ & $.258$ & $.131$\\
$q_k$ & $4$ & $4$ & $-3.198$ & $-3.870$ & $2.462$ & $4.183$ & $-2.032$ & $-4.687$ & $1.963$ & $5.099$ & $-2.142$\\
\hline
\end{tabular}
\caption{First ten steps from the shared initialization, rounded to three decimals.
Compute $q^+=(10q-289x)/11$ and $x^+=(10x+r(q^+))/11$ from $(-4/289,4)$.
Only $q_8$ uses $r(q)=q/2$. All other momenta use the tails of~\eqref{eq:branches}.
The unrounded iterates give $0.10835<E(x_{10}-5/51,q_{10}+8/3)<0.10836$.}
\label{tab:start}
\end{table}

\paragraph{Proof of Theorem~\ref{thm:uniform}.}
Write $\beta=1-\eta$. Let $x_*$ minimize $g+h$ and set $q_*=-\nabla h(x_*)$,
so $\nabla g^*(q_*)=x_*$. After translating the equilibrium to zero,
subtracting the tangent planes gives
\begin{align*}
 P(p)&=g^*(q_*+p)-g^*(q_*)-\langle x_*,p\rangle,\\
 D(u)&=h(x_*+u)-h(x_*)-\langle\nabla h(x_*),u\rangle.
\end{align*}
These functions are nonnegative and vanish at zero. Denote their gradient
Lipschitz constants by $L_P,L_D$, so $L_PL_D\le M$. In these
coordinates one step of~\eqref{eq:method} reads
$p^+=\beta p-\eta\nabla D(u)$, $u^+=\beta u+\eta\nabla P(p^+)$.
Write $v=\nabla P(p^+)$. The supporting plane to $P$ at $p^+$ and
the smoothness bound for $D$ at $u$ give
\begin{align*}
 P(p^+)&\le P(\beta p)-\eta\langle v,\nabla D(u)\rangle
           \le\beta P(p)-\eta\langle v,\nabla D(u)\rangle,\\
 D(u^+)&\le\beta D(u+\eta v/\beta)
           \le\beta D(u)+\eta\langle\nabla D(u),v\rangle
                   +\tfrac{L_D\eta^2}{2\beta}\|v\|^2.
\end{align*}
Since $\|v\|^2\le2L_P P(p^+)$, the cross terms cancel and
\[
 (1-\delta)P(p^+)+D(u^+)\le\beta\bigl(P(p)+D(u)\bigr),
 \qquad \delta=M\eta^2/\beta .
\]
If $\eta<1/(1+M)$, then $\delta<\eta$ and $P+D$ contracts by
$r=\beta/(1-\delta)<1$. Applying the same smoothness inequality to both
gradients bounds them by $O(r^{k/2})$. The two updates sum these gradients
with geometric weights $\beta^j$. Since $\beta<\sqrt r$, the state errors
are also $O(r^{k/2})$.

For sharpness, take $L=1+M>324$, $g(x)=x^2/2$, and $h=F-g$ for
a scalar $1$-strongly convex, $L$-smooth $F$. The secant slopes of $F'$ lie
in $[1,L]$, so $h$ is convex with $\operatorname{Lip}(h')\le L-1$.
Eliminating $q_k$ gives the heavy-ball recurrence
\[
 x_{k+1}=x_k+\beta^2(x_k-x_{k-1})-\eta^2 F'(x_k).
\]
Choose $\eta=36/(L+18)$, so $\beta=(L-18)/(L+18)$. At quadratic
curvature $\lambda\in[1,L]$, the roots have product $\beta^2$ and sum
$2\beta-\eta^2(\lambda-1)$. Since $\eta^2(L-1)<4\beta$ for $L>324$,
the roots are conjugate for $1<\lambda\le L$. At $\lambda=1$ the
repeated root $\beta$ also has asymptotic factor $\beta$, even with the
linear prefactor in $k$. Thus the worst quadratic factor is
$\beta<(L-17)/(L+17)$. Corollary~4.2 of~\cite{fot} applies to every
heavy-ball parameter pair, here $(\eta^2,\beta^2)$, with $\mu=1$ and
admissible constant $17>50/3$ from~\cite[Thm.~3.6]{gtd}.
The strict inequality rules out its slow-quadratic alternative, so
some scalar $F$ and initial pair cycle. Setting
$q_0=(x_0-\beta x_{-1})/\eta$ realizes the pair in~\eqref{eq:method}.
Thus the uniform interval ends at or before $36/(M+19)$. Gradient
initialization would additionally require $x_1=x_0-\eta F'(x_0)$.

\begin{thebibliography}{9}\small\setlength{\itemsep}{1pt}
\bibitem{li} B. Li, A. Sadeghi and G. B. Giannakis.
\href{https://arxiv.org/abs/2110.04243}{Heavy ball momentum for conditional gradient}.
\emph{NeurIPS}, 2021.
\bibitem{lrp} L. Lessard, B. Recht and A. Packard.
\href{https://doi.org/10.1137/15M1009597}{Analysis and design of optimization algorithms via integral quadratic constraints}.
\emph{SIAM J. Optim.} 26, 57--95, 2016.
\bibitem{gtd} B. Goujaud, A. Taylor and A. Dieuleveut.
\href{https://arxiv.org/abs/2307.11291}{Provable non-accelerations of the heavy-ball method}.
\emph{Math. Program.}, 2025.
\bibitem{fot} K. Fotopoulos, M. Helcig, K. Deck and J. Alsbach.
\href{https://arxiv.org/abs/2610.25104}{Non-acceleration of the heavy-ball method in 1D}.
arXiv:2610.25104, 2026.
\bibitem{om} B. O’Donoghue and C. J. Maddison.
\href{https://arxiv.org/abs/1906.02608}{Hamiltonian descent for composite objectives}.
\emph{NeurIPS}, 2019.
\bibitem{lion} L. Chen, B. Liu, K. Liang and Q. Liu.
\href{https://arxiv.org/abs/2310.05898}{Lion secretly solves constrained optimization, as Lyapunov predicts}.
\emph{ICLR}, 2024.
\end{thebibliography}
\end{document}